\documentclass{article}
\usepackage{color}
\usepackage{graphicx}

\usepackage{amsmath}
\usepackage{amsthm}
\usepackage{amssymb}
\usepackage{amsfonts}
\usepackage{mathtools}
\usepackage{centernot}
\usepackage{enumitem}
\usepackage{dsfont}
\usepackage{algorithm}
\usepackage{algpseudocode}
\usepackage{ulem}
\usepackage{booktabs}

\usepackage[colorlinks=true,
            linkcolor=blue,
            citecolor=blue,
            urlcolor=blue]{hyperref}

\newtheorem{deff}{Definition}
\newtheorem{lem}{Lemma}
\newtheorem{thm}{Theorem}

\usepackage{appendix}
\usepackage{bm}
\usepackage{bbm}
\usepackage{comment}

\usepackage{booktabs}
\usepackage{amssymb}
\usepackage{xcolor}
\usepackage{makecell}

\newcommand{\yes}{\textcolor{green!60!black}{$\checkmark$}}
\newcommand{\no}{\textcolor{red!75!black}{$\times$}}

\title{Instance-Wise Acceleration of the Heavy-Ball Method via Negative Gradient Norm Regularization}
\author{
    Shunki Arata\\
    \small Graduate School of Information \small Science and Technology, 
    \small The University of Tokyo\\
    \small Tokyo, Japan\\
    \small \texttt{arata-shunki147@g.ecc.u-tokyo.ac.jp}
}
\date{}

\begin{document}

\maketitle
\begin{abstract}
We study the minimization of smooth objective functions under the assumption that the initial point is sufficiently close to a local minimizer satisfying certain regularity conditions on the Hessian. In this setting, the Heavy-Ball (HB) method is known to achieve the optimal worst-case convergence rate among several classes of first-order methods. From the perspective of instance-wise optimal convergence rates, however, the optimal rate achievable by HB is determined by the condition number of the Hessian at the local minimizer. This result reveals a limitation of HB on ill-conditioned problems, despite its worst-case optimality over the considered function class.

To overcome this limitation, we propose the Negative Gradient Norm Regularized Heavy-Ball (NGNR-HB) method, which applies HB to a recursively regularized objective function whose gradient is approximated using only first-order oracle information. 
It is shown that NGNR-HB preserves the worst-case optimality of HB among oblivious first-order methods while improving its achievable instance-wise convergence rate. In particular, for any objective function in the considered function class, NGNR-HB achieves superlinear convergence with a sufficiently large regularization depth. These results demonstrate that negative gradient norm regularization can substantially improve the instance-wise convergence properties of first-order optimization methods without sacrificing their worst-case guarantees.
\end{abstract}


\section{Introduction}
We consider the minimization of a smooth objective function
$f \in \mathcal{F}_{\mu,L}$, where
\[
\mathcal{F}_{\mu,L}
=
\left\{
f \in C^\infty(\mathbb{R}^d)
\;\middle|\;
\nabla f(w^*) = 0,\quad
\mu I \preceq \nabla^2 f(w^*) \preceq LI,\quad
0 < \mu \leq L < \infty
\right\}.
\]
Such objective functions commonly arise in applications such as nonlinear parameter estimation and inverse problems \cite{Lopez:Nonlinear-Ill-Posed-Problem+2015}, as well as machine learning \cite{Sagun:Empirical-Hessian-Analysis+2018}.
Throughout this paper, we assume that the optimization algorithm has access only to a first-order oracle, which returns the gradient of $f$ at a given point.
This restriction is motivated by high-dimensional settings, in which explicitly forming and storing the full Hessian can be computationally and memory-intensive.

As a representative first-order optimization algorithm, we consider the Heavy-Ball (HB) method, defined by
\[
w_{t+1}
=
w_t - \eta \nabla f(w_t) + \beta(w_t-w_{t-1}),
\]
where $w_0,w_{-1}\in\mathbb{R}^d$ are arbitrary initial points and $\eta,\beta\geq 0$ are algorithmic parameters.
For a convergent sequence $\{w_t\}$ generated by HB, the asymptotic convergence rate is evaluated by the R-convergence factor:
\[
    \limsup_{t\to\infty}\|w_t-w^*\|^{1/t}.
\]
We evaluate the performance of HB in terms of its worst-case and instance-wise convergence rates over $\mathcal{F}_{\mu,L}$.
The worst-case convergence rate represents the rate for the hardest instance $f\in \mathcal{F}_{\mu,L}$ and the instance-wise convergence rate represents the rate for a fixed objective function $f\in\mathcal{F}_{\mu,L}$.
Worst-case rates are important for assessing the robustness of an algorithm, whereas instance-wise rates can provide a more representative characterization of its practical performance.
In particular, instance-wise rates are practically relevant because practitioners often tune algorithmic parameters—for example, through grid search—to achieve faster convergence on a given objective function.

Polyak \cite{Polyak:Some-Methods-of-Speeding-Up+1964} established a local worst-case convergence rate for HB over $\mathcal{F}_{\mu,L}$:
\[
\limsup_{t\to\infty}
\|w_t-w^*\|^{1/t}
\leq
\frac{\sqrt{L/\mu}-1}{\sqrt{L/\mu}+1},
\]
provided that the initial points $(w_0,w_{-1})$ are sufficiently close to $(w^*,w^*)$ and the algorithmic parameters are appropriately chosen.
Furthermore, with these parameter choices, HB has been shown to be optimal among first-order optimization methods in certain algorithmic classes and under appropriate assumptions \cite{Nesterov:Lectures-on-Convex-Optimization+2018, Arjevani:Lower-Upper-Bounds-in-Smooth-Strongly-Convex-Optimization+2016, Arjevani:Oblivious-First-Order-Methods+2016, Ugrinovskii:Asymptotic-Optimality-of-HB+2023}.

Following the analysis of Polyak \cite{Polyak:Some-Methods-of-Speeding-Up+1964}, we establish that, for an objective function $f\in\mathcal{F}_{\mu,L}$ and almost all initial points $(w_0,w_{-1})$ sufficiently close to $(w^*,w^*)$, the best instance-wise convergence rate of HB is given by
\[
\inf_{\eta, \beta\ge 0}\limsup_{t\to\infty}
\|w_t-w^*\|^{1/t}
=
\frac{\sqrt{\lambda_{\max}(\nabla^2 f(w^*))/\lambda_{\min}(\nabla^2 f(w^*))}-1}{\sqrt{\lambda_{\max}(\nabla^2 f(w^*))/\lambda_{\min}(\nabla^2 f(w^*))}+1},
\]
where $\lambda_{\max}(\nabla^2 f(w^*))$ and $\lambda_{\min}(\nabla^2 f(w^*))$ denote the maximum and minimum eigenvalues of $\nabla^2 f(w^*)$, respectively.
Thus, although HB achieves the optimal worst-case convergence rate over $\mathcal{F}_{\mu,L}$, its optimal instance-wise local convergence factor is still governed by the condition number $\lambda_{\max}(\nabla^2 f(w^*))/\lambda_{\min}(\nabla^2 f(w^*))$.
Ill-conditioned problems are ubiquitous in practical optimization, arising in applications such as nonlinear parameter estimation and inverse problems \cite{Lopez:Nonlinear-Ill-Posed-Problem+2015}, as well as deep learning \cite{Sagun:Empirical-Hessian-Analysis+2018, Arjevani:Theoretical-Hessian-Analysis+2020}.

To mitigate this limitation, we propose Negative Gradient Norm Regularized Heavy-Ball method (NGNR-HB), which improves the optimal instance-wise convergence rate while preserving worst-case optimality of HB. 
NGNR-HB updates the sequence as
\[
w_{t+1} = w_t - \eta v_{K}^{\epsilon}(w_t) + \beta(w_t-w_{t-1}),
\]
where $v_{K}^{\epsilon}(w_t)$ is a numerical approximation of the gradient $\nabla \phi_K(w_t)$, with $\phi_K$ recursively defined as
\begin{align*}
    \phi_k = \phi_{k-1} - \alpha_{k-1}\|\nabla \phi_{k-1}\|^2, \quad k\in \{1,\ldots, K\},
\end{align*}
starting from $\phi_0=f$.
Thus, NGNR-HB can be regarded as an approximate implementation of HB applied to the recursively negative-gradient-norm-regularized objective function $\phi_K$.
We must approximate the gradient $\nabla \phi_K(w_t)$ because it cannot be computed directly using only a first-order gradient oracle for $f$.
Consequently, our approximation requires $2^K$ gradient evaluations of $f$ per update; therefore, we evaluate the convergence rate per gradient evaluation, given by $\limsup_{t\to\infty}\|w_t-w^*\|^{1/\left(t2^K\right)}$.

The contributions of this paper are summarized as follows:
\begin{itemize}
    \item[(i)] Both HB and NGNR-HB with any $K\in \mathbb{N}$ are optimal on $\mathcal{F}_{\mu, L}$ among oblivious first-order methods given in Definition \ref{def:oblivious-first-order-method}, in the sense that for any oblivious first-order method, its worst-case convergence rate is equal to or worse than those of HB and NGNR-HB.
    

    \item[(ii)] 
    Let $\hat{\mathcal{F}}_{\mu, L}=\left\{f\in \mathcal{F}_{\mu, L} \mid \lambda_{\min}(\nabla^2 f(w^*))=\mu,\, \lambda_{\max}(\nabla^2 f(w^*))=L\right\}$. 
    For any $K\in\mathbb{N}$, there exists a family of non-empty subsets $\{\mathcal{G}_{K, q}\}_{q}$ satisfying $\hat{\mathcal{F}}_{\mu, L} =\bigcup_{q\in \left[0,\frac{\sqrt{L}-\sqrt{\mu}}{\sqrt{L}+\sqrt{\mu}}\right]} \mathcal{G}_{K, q}$ such that, for any $q\in \left[0,\frac{\sqrt{L}-\sqrt{\mu}}{\sqrt{L}+\sqrt{\mu}}\right]$ and $f\in\mathcal{G}_{K, q}$, the instance-wise convergence rate achievable by NGNR-HB is $q$, whereas that of HB is $\frac{\sqrt{L}-\sqrt{\mu}}{\sqrt{L}+\sqrt{\mu}}$.

    \item[(iii)] For every $f\in \hat{\mathcal{F}}_{\mu, L}$, there exists a subset $I\subset \mathbb{N}$ with $|I|\le d-1$ such that NGNR-HB with any $K\in \mathbb{N}\setminus I$ strictly improves the achievable instance-wise convergence rate compared with that of HB.

    \item[(iv)] For any $f\in \mathcal{F}_{\mu, L}$, NGNR-HB with $K\ge d-1$ achieves the optimal instance-wise convergence rate of $0$ (i.e., superlinear convergence).
\end{itemize}

\section{Related work}

\subsection{First-order methods on quadratic functions}
We review lower-bound results for first-order methods on smooth
strongly convex quadratic functions. 
Since first-order methods generate the sequence iterative manner, they can use the information of past sequence and gradient values to generate the next point.
Hence, first-order methods are distinguished by stationary and obliviousness. 
Here, a method is called
stationary if its algorithmic parameters are fixed across iterations and called oblivious if the rules for choosing its algorithmic
parameters and evaluation points do not depend on the information
obtained from oracle evaluations. 

Nemirovski and Yudin~\cite{Nesterov:Lectures-on-Convex-Optimization+2018}
established classical lower bounds without
requiring stationarity or obliviousness. In the finite-dimensional
setting, however, these results impose a dimension-dependent
restriction on the number of iterations. 
Arjevani et al. \cite{Arjevani:Lower-Upper-Bounds-in-Smooth-Strongly-Convex-Optimization+2016} and Arjevani and
Shamir~\cite{Arjevani:Oblivious-First-Order-Methods+2016} established iteration-complexity lower bounds for matrix-coefficient first-order methods.
In particular, Arjevani et al. \cite{Arjevani:Lower-Upper-Bounds-in-Smooth-Strongly-Convex-Optimization+2016} considered stationary non-oblivious methods, whereas Arjevani and
Shamir~\cite{Arjevani:Oblivious-First-Order-Methods+2016} considered non-stationary oblivious methods.
Their construction may select a different hard quadratic instance
for each iteration budget. In contrast, Arjevani et al.
\cite{Arjevani:Lower-Upper-Bounds-in-Smooth-Strongly-Convex-Optimization+2016}
However, Arjevani et al.
\cite{Arjevani:Lower-Upper-Bounds-in-Smooth-Strongly-Convex-Optimization+2016} construct the hard instance depending on the iteration $t$, not indicating the existence of the hard instance against the method.
More recently, Ugrinovskii et al.
\cite{Ugrinovskii:Asymptotic-Optimality-of-HB+2023}
studied a class of stationary and oblivious methods and established
the asymptotic worst-case optimality of the heavy-ball method. 

Our proposed method, NGNR-HB, is not covered by algorithmic class considered by Ugrinovskii et al. \cite{Ugrinovskii:Asymptotic-Optimality-of-HB+2023}.
Moreover, although NGNR-HB is covered by the algorithmic classes considered by \cite{Arjevani:Lower-Upper-Bounds-in-Smooth-Strongly-Convex-Optimization+2016} and \cite{Arjevani:Oblivious-First-Order-Methods+2016}, the particular lower-bound theorems impose different additional restrictions: \cite{Arjevani:Lower-Upper-Bounds-in-Smooth-Strongly-Convex-Optimization+2016} requires the hessian matrix to be diagonal; Arjevani and
Shamir~\cite{Arjevani:Oblivious-First-Order-Methods+2016} do not generally give one fixed hard instance that works for all iteration budgets.
Hence, we newly consider stationary but non-oblivious methods, including
NGNR-HB.
Table~\ref{tab:comparison} summarizes
the main distinctions among the existing lower-bound results and ours.

\begin{table}[t]
\centering
\caption{\textbf{Comparison of lower-bound results for first-order optimization methods.} \yes\ indicates that the corresponding restriction is absent, except in the last column, where it indicates that a fixed worst instance exists.}
\label{tab:comparison}
\begin{tabular}{lcccc}
\toprule
Work
& Iteration
& Stationarity
& Obliviousness
& Fixed worst instance \\
\midrule
\cite{Nesterov:Lectures-on-Convex-Optimization+2018}
& \no
& \yes
& \yes
& \yes \\

\cite{Arjevani:Oblivious-First-Order-Methods+2016}
& \yes
& \yes
& \no
& \no \\

\cite{Arjevani:Lower-Upper-Bounds-in-Smooth-Strongly-Convex-Optimization+2016}
& \yes
& \no
& \yes
& \yes \\

\cite{Ugrinovskii:Asymptotic-Optimality-of-HB+2023}
& \yes
& \no
& \no
& \yes\\

\textbf{This work}
& \yes
& \yes
& \no
& \yes\\
\bottomrule
\end{tabular}
\end{table}

\subsection{Non-worst-case analysis of HB}

Worst-case convergence rates provide a fundamental measure for evaluating first-order optimization methods. However, they do not necessarily reflect the typical performance of an algorithm over a distribution of problem instances, nor do they reveal how convergence behavior depends on the particular structure of an individual problem. These limitations have motivated the study of alternative performance criteria, including average-case and instance-wise analyses.

For average-case analysis, Pedregosa and Scieur~\cite{Pedregosa:Spectral-Density-Estimation+2020} developed a framework for analyzing first-order methods on random quadratic optimization problems based on the expected spectral distribution of the Hessian. In particular, they showed how this distribution can be used to characterize average-case convergence and derive accelerated methods tailored to different spectral distributions. Building on this perspective, Scieur and Pedregosa~\cite{Scieur:Average-Case-Optimality-of-HB+2020} established the universal average-case optimality of Polyak momentum, also known as the Heavy-Ball (HB) method. Specifically, they proved that, under mild assumptions, the parameters of any average-case optimal method in their framework converge asymptotically to those of Polyak momentum. More recently, Cunha et al.~\cite{Cunha:Only-Tails-Matter+2022} further investigated average-case optimization by showing that the asymptotic average-case complexity is determined by the concentration of eigenvalues near the edges of the expected spectral distribution. They also introduced the Generalized Chebyshev method, which achieves asymptotic optimality under assumptions on this edge concentration.

Several works have also investigated the convergence properties of
Heavy-Ball variants beyond standard worst-case analysis.
Goujaud et al.~\cite{Goujaud:Super-Acceleration-with-Cyclical+2022}
analyzed Heavy-Ball with cyclical step sizes for quadratic
objectives, exploiting the spectral structure of the Hessian.
In particular, they showed that cyclical step sizes can achieve
faster worst-case convergence rates when the Hessian spectrum
is contained in a union of disjoint intervals, and they also
established local convergence rates beyond quadratic objectives.
Goujaud et al.~\cite{Goujaud:Adaptive-Polyak-Momentum-Method+2024}
proposed an adaptive Polyak momentum method for convex quadratic
minimization, which is equivalent to a variant of the conjugate
gradient method and enjoys finite-time convergence and
instance optimality. More recently, He and
Zhang~\cite{He:Heavy-Ball-under-Randomized-Schedules+2026}
studied Heavy-Ball with predefined randomized parameter schedules
and established improved last-iterate convergence rates for
general smooth convex objectives.
Since the analyses of both Goujaud et al.~\cite{Goujaud:Super-Acceleration-with-Cyclical+2022} and Goujaud et al.~\cite{Goujaud:Adaptive-Polyak-Momentum-Method+2024} rely on $L$-smooth, $\mu$-strongly convex quadratic approximations, their approaches can be combined with our negative gradient norm regularization framework.

\subsection{Gradient norm regularization}

Gradient norm regularization (GNR) has primarily been studied as a mechanism for understanding and enhancing the implicit regularization of gradient descent (GD), rather than for improving its convergence rate.
\cite{Barrett:Implicit-Gradient-Regularization+2022} showed that, to first order in the step size, the trajectory of GD can be approximated by a modified gradient flow corresponding to an objective with a positive gradient norm penalty.
This implicit regularization has been associated with a preference for flatter minima, which have been empirically linked to better generalization performance \cite{Hochreiter:Flat-Minima+1997, Keskar:Generalization-Gap-and-Sharp-Minima+2017, Jiang:Fantastic-Generalization-Measures+2020}.
Motivated by this implicit regularization effect, GD with positive gradient norm regularization was subsequently proposed to enhance the preference of GD for flatter minima \cite{Barrett:Implicit-Gradient-Regularization+2022, Zhao:Explicit-Gradient-Regularization+2022}.

Since computing the gradient of $\|\nabla f(w)\|^2$ requires a Hessian-vector product, \cite{Zhao:Explicit-Gradient-Regularization+2022} proposed an efficient first-order approximation based on finite differences, which we also adopt in this paper.
\cite{Karakida:Efficient-Finite-Difference-Computation+2023} investigated efficient finite-difference implementations of gradient regularization, showing that a particular scheme involving both gradient ascent and descent can reduce computational costs and influence generalization performance.
Although \cite{Zhao:Explicit-Gradient-Regularization+2022} numerically demonstrated that GD with positive gradient norm regularization can converge to flatter minima and achieve better generalization performance than GD, \cite{Zhao:Gradient-Regularization-Be-Harmful+2024} showed that gradient regularization can also have adverse effects in adaptive optimization, particularly when combined with learning-rate warmup.

\section{Methods}
Let $f\in \mathcal{F}_{\mu, L}$ be the objective function to be minimized. 
For positive integer $K\in\mathbb{N}$, we construct the potential $\phi_K:\mathbb{R}^d\to \mathbb{R}$ recursively by adding negative gradient norm regularization:
\begin{align}\label{eq:phi}
    \phi_k = \phi_{k-1} - \alpha_{k-1}\|\nabla \phi_{k-1}\|^2, \quad k\in \mathbb{N},
\end{align}
with $\phi_0=f$ and $\alpha_{k}\ge 0$ for all $k\in \mathbb{N}\cup\{0\}$.
Throughout this paper, $\|\cdot\|$ denotes the Euclidean norm. 
Since $f\in C^{\infty}(\mathbb{R}^d)$, it follows inductively that $\phi_k\in C^{\infty}(\mathbb{R}^d)$ for all $k\ge 0$; thus, the recurrence \eqref{eq:phi} is well-defined.
In our convergence analysis, we adopt the sequence $\{\alpha_{k}\}_{k\ge 0}$ specified in Lemma \ref{lem:condition-number-at-minima}, which ensures that $\nabla^2 \phi_{K}(w^*)$ remains non-degenerate, analogous to $\nabla^2 f(w^*)$.

\begin{lem}\label{lem:condition-number-at-minima}
    Let $f\in \mathcal{F}_{\mu, L}$ and define the sequences $\{L_k\}_{k\ge 0}$ and $\{\mu_k\}_{k\ge 0}$ recursively by
    \begin{align*}
        L_{k}=\frac{L_{k-1} + \mu_{k-1}}{4}, 
        \quad
        \mu_{k}= \frac{L_{k-1}\mu_{k-1}}{L_{k-1} + \mu_{k-1}},
        \quad k\in \mathbb{N},
    \end{align*}
    with $L_0=L$ and $\mu_0=\mu$.
    Then, for any $K\in\mathbb{N}$, the potential $\phi_K$ given by \eqref{eq:phi} with $\phi_0=f$ and $\alpha_{k} = 1/(2(L_{k}+\mu_{k}))$ for all $k\in \mathbb{N}\cup\{0\}$ satisfies
    \begin{align*}
        \mu_K I \preceq \nabla^2 \phi_{K}(w^*) \preceq L_K I.
    \end{align*}
\end{lem}

\begin{proof}
    We first observe that $\nabla \phi_k(w^*)=0$ for every integer $k\ge 0$.
    This follows by induction from the base case $\nabla \phi_0(w^*)=\nabla f(w^*)=0$ and the gradient identity $\nabla \phi_{k+1}(w^*) = \left(I-2\alpha_k\nabla^2\phi_k(w^*)\right)\nabla \phi_k(w^*)$.

    Using this identity, the Hessian of $\phi_{k+1}$ at $w^*$ is given by
    \begin{align*}
        \nabla^2 \phi_{k+1}(w^*) 
        &= \left(I-2\alpha_k \nabla^2 \phi_{k}(w^*)\right)\nabla^2 \phi_{k}(w^*) - 2\alpha_k\nabla^3 \phi_{k}(w^*)[\nabla \phi_{k}(w^*)]\\
        &= \left(I-2\alpha_k \nabla^2 \phi_{k}(w^*)\right)\nabla^2 \phi_{k}(w^*).
    \end{align*}
    
    We now prove the lemma by induction.
    For the base case $k=0$, the claim holds immediately since $\phi_0=f$, $L_0=L$, and $\mu_0=\mu$.
    Next, assume that $\mu_k I \preceq \nabla^2 \phi_{k}(w^*) \preceq L_k I$ for some integer $k\ge 0$.
    Let $\Lambda_k$ denote the set of eigenvalues of $\nabla^2 \phi_k(w^*)$.
    By the induction hypothesis, we have 
    \[
        \mu_k \le \min\Lambda_k \le \max\Lambda_k \le L_k.
    \]
    Moreover, since $\nabla^2 \phi_{k+1}(w^*)=\left(I-2\alpha_k \nabla^2 \phi_{k}(w^*)\right)\nabla^2 \phi_{k}(w^*)$, the eigenvalues of $\nabla^2 \phi_{k+1}(w^*)$ are given by
    \[
        \Lambda_{k+1} = \left\{ (1-2\alpha_k\lambda)\lambda \mid \lambda \in \Lambda_k \right\}
        = \left\{ \left(1-\frac{\lambda}{L_k+\mu_k}\right)\lambda \mid \lambda \in \Lambda_k \right\}.
    \]

    Using these relations, we obtain
    \begin{align*}
        \min\Lambda_{k+1}
        &=\min_{\lambda\in \Lambda_k}\left(1-\frac{\lambda}{L_k+\mu_k} \right)\lambda\\
        &\ge\min_{\lambda\in [\mu_k, L_k]}\left(1-\frac{\lambda}{L_k+\mu_k} \right)\lambda\\
        &=\min\left(\left(1-\frac{\mu_k}{L_k+\mu_k}\right)\mu_k, 
        \ \left(1-\frac{L_k}{L_k+\mu_k}\right)L_k\right)\\
        &=\frac{L_{k}\mu_{k}}{L_{k}+\mu_{k}}\\
        &=\mu_{k+1}
    \end{align*}
    and
    \begin{align*}
        \max\Lambda_{k+1}
        &=\max_{\lambda\in \Lambda_k}\left(1-\frac{\lambda}{L_k+\mu_k} \right)\lambda\\
        &\le \max_{\lambda\in [\mu_k, L_k]}\left(1-\frac{\lambda}{L_k+\mu_k} \right)\lambda\\
        &=\frac{L_k+\mu_k}{4}\\
        &=L_{k+1}.
    \end{align*}
    Thus, $\mu_{k+1} I \preceq \nabla^2 \phi_{k+1}(w^*) \preceq L_{k+1} I$, which completes the induction and yields
    \begin{align*}
        \mu_{k}I \preceq \nabla^2 \phi_{k}(w^*) \preceq L_{k}I, \quad \forall k\in \mathbb{N}.
    \end{align*}
\end{proof}

Using the constructed potential $\phi_K$, we define exact NGNR-HB as
\[
    w_{t+1} = w_t - \eta \nabla \phi_K(w_t) + \beta(w_t-w_{t-1}),
\]
where $\beta, \eta>0$ are parameters and $w_{-1},w_0\in\mathbb{R}^d$ are initial points.
Since $\nabla \phi_K$ involves higher-order derivatives of $f$, we approximate $\nabla \phi_K(w)$ with an estimator $v_K^{\epsilon}(w)$ defined recursively via finite differences:
\begin{align*}
    v_k^{\epsilon}(w) = v_{k-1}^{\epsilon}(w) - 2\alpha_{k-1}\frac{v_{k-1}^{\epsilon}\left(w+\epsilon v_{k-1}^{\epsilon}(w)\right)-v_{k-1}^{\epsilon}\left(w\right)}{\epsilon}, \quad \forall k \in \{1, \dots, K\},
\end{align*}
with $v_0^{\epsilon} = \nabla \phi_0 = \nabla f$.
Replacing $\nabla \phi_K$ with $v_K^{\epsilon}$, we obtain our proposed method, NGNR-HB, formulated as
\[
    w_{t+1} = w_t - \eta v_{K}^{\epsilon}(w_t) + \beta(w_t-w_{t-1}),
\]
with parameters $K\in \mathbb{N}$, $\{\alpha_k\}_{k=0}^{K-1}$, and $\beta, \eta>0$, and initial points $w_{-1},w_0\in\mathbb{R}^d$.
In each iteration, NGNR-HB evaluates the gradient of $f$ at $2^K$ distinct points.
These evaluations cannot be parallelized because they must be performed sequentially.
However, executing the recursion in depth-first order yields a memory complexity of $\mathcal{O}(dK)$.

Lemma \ref{lem:FD-module} provides the key insight that at any local minimum of $f$, the approximate gradient $v_K^{\epsilon}$ and its derivative match those of $\nabla \phi_K$ exactly.
Together with the smoothness of $v_K^{\epsilon}$, this property implies that the dynamics of NGNR-HB can be linearized around local minima with asymptotically small error.

\begin{lem}\label{lem:FD-module}
    For any $f\in \mathcal{F}_{\mu, L}$,  $K\in\mathbb{N}$, $\epsilon>0$, and $\{\alpha_k\}_{k=0}^{K-1}$, the following properties hold:
    \begin{enumerate}
        \item[(i)] $v_K^{\epsilon}\in C^{\infty}(\mathbb{R}^d;\mathbb{R}^d)$.
        \item[(ii)] $v_K^{\epsilon}(w^*) = 0$.
        \item[(iii)] $Dv_K^{\epsilon}(w^*) = \nabla^2 \phi_K(w^*)$.
    \end{enumerate}
\end{lem}

\begin{proof}
\begin{enumerate}
    \item[(i)] Since $f \in C^{\infty}(\mathbb{R}^d)$, we have $v_0^{\epsilon} = \nabla f \in C^{\infty}(\mathbb{R}^d;\mathbb{R}^d)$.
    Because each $v_k^{\epsilon}$ is constructed from $v_{k-1}^{\epsilon}$ via linear combinations and compositions of smooth mappings, it follows inductively that $v_K^{\epsilon} \in C^{\infty}(\mathbb{R}^d;\mathbb{R}^d)$.

    \item[(ii)] We prove that $v_k^{\epsilon}(w^*) = 0$ for all $0 \le k \le K$ by induction.
    The base case $k=0$ holds since $v_0^{\epsilon}(w^*) = \nabla f(w^*) = 0$, and the inductive step follows directly from the recurrence
    \begin{align*}
        v_{k+1}^\epsilon(w^*)
        =
        v_k^\epsilon(w^*)
        -2\alpha_k
        \frac{
        v_k^\epsilon(w^*+\epsilon v_k^\epsilon(w^*))
        -v_k^\epsilon(w^*)
        }{\epsilon}.
    \end{align*}

    \item[(iii)] We prove that $Dv_k^{\epsilon}(w^*) = \nabla^2 \phi_k(w^*)$ for all $0 \le k \le K$ by induction.
    For the base case $k=0$, we have $Dv_0^{\epsilon}(w^*) = \nabla^2 f(w^*) = \nabla^2 \phi_0(w^*)$.
    For the inductive step, differentiating the recurrence for $v_{k+1}^{\epsilon}$ at $w^*$ via the chain rule yields
    \begin{align*}
        Dv_{k+1}^\epsilon(w^*)
        &=
        Dv_k^\epsilon(w^*)
        -2\alpha_k
        \frac{
        Dv_k^\epsilon(w^*+\epsilon v_k^\epsilon(w^*))\left(I+\epsilon Dv_k^\epsilon(w^*)\right)
        -Dv_k^\epsilon(w^*)
        }{\epsilon}\\
        &=
        \left(I-2\alpha_kDv_k^\epsilon(w^*)\right)Dv_k^\epsilon(w^*),
    \end{align*}
    where the second equality uses $v_k^{\epsilon}(w^*) = 0$ from (ii).
    Comparing this relation with the Hessian identity
    \[
        \nabla^2 \phi_{k+1}(w^*) = \left(I-2\alpha_k \nabla^2 \phi_{k}(w^*)\right)\nabla^2 \phi_{k}(w^*),
    \]
    we conclude by the induction hypothesis that $Dv_{k+1}^{\epsilon}(w^*) = \nabla^2 \phi_{k+1}(w^*)$.
\end{enumerate}
\end{proof}

\section{Convergence results}

In Section \ref{subsection:Worst-Case}, we show that both HB and NGNR-HB are optimal on $\mathcal{F}_{\mu,L}$ among non-stationary first-order methods.
In Section \ref{subsection:Insatnce-wise}, we demonstrate the advantage of NGNR-HB over HB by analyzing their instance-wise optimal convergence rates.

In general, the computational bottle neck of the first-order methods is the number of evaluations of gradient, rather than calculating weighted sum of them.
NGNR-HB requires \(2^K\) gradient evaluations in each iteration.
Therefore, we analyze local asymptotic linear convergence rate per gradient evaluation, expressed as $\limsup_{t \to \infty} \|w_t - w^*\|^{1/\left(t 2^K\right)}$.

\subsection{Worst Case Optimality}\label{subsection:Worst-Case}

Since $\phi_0=f$ by definition, NGNR-HB with $K=0$ coincides with standard HB. 
The following theorem specifies the parameter choices under which NGNR-HB and HB achieve the same worst-case asymptotic convergence rate per gradient evaluation on $\mathcal{F}_{\mu,L}$.

\begin{thm}[Worst-Case Upper Bound]\label{thm:worst-case-upper-bound}
    For any $K\in \mathbb{N}\cup\{0\}$ and $f\in \mathcal{F}_{\mu, L}$, there exists a neighborhood $S$ of $(w^*,w^*)$ in $\mathbb{R}^{2d}$ such that, for any initial point $(w_0,w_{-1})\in S$, NGNR-HB with parameters
    \[
        \beta=\left(\frac{\sqrt{L_K}-\sqrt{\mu_K}}{\sqrt{L_K}+\sqrt{\mu_K}}\right)^2, 
        \quad \eta=\frac{4}{(\sqrt{L_K}+\sqrt{\mu_K})^2},
    \]
    and, if $K\geq 1$,
    \[
    \alpha_k=\frac{1}{2(\mu_k+L_k)},
    \qquad k=0,\ldots,K-1,
    \]
    where $\{L_k\}_{k\ge 0}^{K-1}$ and $\{\mu\}_{k\ge 0}^{K-1}$ are defined as in Lemma \ref{lem:condition-number-at-minima}, satisfies 
    \[
        \limsup_{t \to \infty} \|w_t - w^*\|^{1/\left(t 2^K\right)} \le \frac{\sqrt{L/\mu}-1}{\sqrt{L/\mu}+1}.
    \]
\end{thm}

\begin{proof}
    Fix $K\in \mathbb{N}\cup\{0\}$.
    We express the NGNR-HB iteration as a first-order dynamical system $z_{t+1} = G(z_t)$ on $\mathbb{R}^{2d}$, where $z_t \coloneqq (w_t, w_{t-1})^\top \in \mathbb{R}^{2d}$ and
    \[
        G\begin{pmatrix} w_t \\ w_{t-1} \end{pmatrix} = \begin{pmatrix} w_t - \eta v_K^{\epsilon}(w_t) + \beta (w_t - w_{t-1}) \\ w_t \end{pmatrix}.
    \]
    The state $z^* \coloneqq (w^*, w^*)^\top$ is a fixed point of $G$ since $v_K^{\epsilon}(w^*) = 0$ by Lemma \ref{lem:FD-module}(ii).
    Since $Dv_K^{\epsilon}(w^*) = \nabla^2 \phi_K(w^*)$ by Lemma \ref{lem:FD-module}(iii), the Jacobian matrix of $G$ evaluated at $z^*$ is given by the block matrix
    \[
        DG(z^*)  
        = \begin{pmatrix} (1 + \beta)I_d - \eta \nabla^2 \phi_K(w^*) & -\beta I_d \\ I_d & 0 \end{pmatrix}.
    \]
    By Lemma \ref{lem:condition-number-at-minima},
    \[
        \mu_K I \preceq \nabla^2 \phi_K(w^*) \preceq L_K I
    \]
    with $0 < \mu_K \le L_K < \infty$.
    Following Polyak's heavy-ball analysis \cite{Polyak:Some-Methods-of-Speeding-Up+1964}, this choice of $\beta$ and $\eta$ ensures that the spectral radius of $DG(z^*)$ satisfies $\rho(DG(z^*)) \le \frac{\sqrt{\kappa_K}-1}{\sqrt{\kappa_K}+1} < 1$.
    By Lemma \ref{lem:FD-module}(i), Ostrowski's theorem \cite[Theorem 10.1.3]{Ortega:Iterative-Solution-of-Nonlinear-Equations+1970} ensures that there exists an open neighborhood $S \subset \mathbb{R}^{2d}$ of $z^* = (w^*, w^*)^\top$ such that every trajectory initialized at $z_0 = (w_0, w_{-1})^\top \in S$ satisfies $\lim_{t\to\infty} z_t = z^*$ and
    \[
        \limsup_{t \to \infty} \|z_t - z^*\|^{1/t} \le \frac{\sqrt{\kappa_K}-1}{\sqrt{\kappa_K}+1}.
    \]
    Since $\|w_t-w^*\|^2 = \|z_t-z^*\|^2 - \|w_{t-1}-w^*\|^2 \le \|z_t-z^*\|^2$, it follows that $\lim_{t\to\infty} w_t = w^*$ and
    \[
        \limsup_{t \to \infty} \|w_t - w^*\|^{1/t} \le \frac{\sqrt{\kappa_K}-1}{\sqrt{\kappa_K}+1}.
    \]
    For any $k\in \mathbb{N}\cup\{0\}$, we have
    \begin{align*}
        \kappa_{k+1} 
        = \frac{L_{k+1}}{\mu_{k+1}}
        = \frac{\left(L_k+\mu_k\right)^2}{4L_k\mu_k}
        = \frac{\left(1+\kappa_k\right)^2}{4\kappa_k}.
    \end{align*}
    Hence, for any $k\in \mathbb{N}\cup\{0\}$,
    \begin{align*}
        \frac{\sqrt{\kappa_{k+1}}-1}{\sqrt{\kappa_{k+1}}+1}
        = \frac{\sqrt{\frac{\left(1+\kappa_k\right)^2}{4\kappa_k}}-1}{\sqrt{\frac{\left(1+\kappa_k\right)^2}{4\kappa_k}}+1}
        = \frac{1 + \kappa_k - 2\sqrt{\kappa_k}}{1 + \kappa_k + 2\sqrt{\kappa_k}}
        = \left(\frac{\sqrt{\kappa_{k}}-1}{\sqrt{\kappa_{k}}+1}\right)^2.
    \end{align*}
    Applying this identity recursively from $k=0$ to $K-1$ with $\kappa_0 = \kappa$ yields
    \[
        \limsup_{t \to \infty} \|w_t - w^*\|^{1/t} \le \left(\frac{\sqrt{L/\mu}-1}{\sqrt{L/\mu}+1}\right)^{2^K}.
    \]
    Taking the $2^K$-th root of both sides completes the proof.
\end{proof}

We next establish a lower bound on the asymptotic convergence rate by defining the class of oblivious first-order methods as follows.
\begin{deff}\label{def:oblivious-first-order-method}
Fix an integer $m\geq 1$. An oblivious first-order method with $m$ gradient
evaluations per iteration is defined by
\[
\begin{aligned}
w_t &= w_0-\sum_{i=0}^{mt-1} a_{t,i}\nabla f(z_i), && t\geq 1,\\
z_j &= w_0-\sum_{i=0}^{j-1} b_{j,i}\nabla f(z_i), && j\geq 1,
\end{aligned}
\]
where $w_0\in\mathbb{R}^d$ is the initial point, $w_t\in\mathbb{R}^d$ is the output point after
$t$ iterations, and $z_j\in\mathbb{R}^d$ is the $j$-th gradient evaluation point.
We set $z_0=w_0$. The coefficients
\[
\{a_{t,i}\}_{t\geq 1,\ 0\leq i<mt},\qquad \{b_{j,i}\}_{j\geq 1,\ 0\leq i<j}
\]
are predetermined real numbers independent of the objective function $f$.
\end{deff}

Clearly, the class of oblivious first-order methods given in Definition~\ref{def:oblivious-first-order-method} includes Gradient Descent~\cite{Nesterov:Lectures-on-Convex-Optimization+2018}, Nesterov's Accelerated Gradient~\cite{Nesterov:NAG+1983}, HB, and NGNR-HB. 
Theorem~\ref{thm:lower-bound} establishes a lower bound on the asymptotic convergence rate over $\mathcal{F}_{\mu, L}$ for this class of methods.

\begin{thm}\label{thm:lower-bound}
Let $m\geq 1$, and consider an oblivious first-order method with $m$ gradient
evaluations per iteration. Suppose that the initial point satisfies
$w_0\neq w^*$. Then, for any $\mu,L$ with $0<\mu<L$,
\[
\sup_{f\in\mathcal{F}_{\mu,L}}\ \limsup_{t\to\infty}\|w_t-w^*\|^{1/(mt)}
\;\geq\;
\frac{\sqrt L-\sqrt\mu}{\sqrt L+\sqrt\mu}.
\]
\end{thm}

\begin{proof}
For each $\lambda\in[\mu,L]$, consider the quadratic function
\[
f_\lambda(w)=\frac{\lambda}{2}\|w-w^*\|^2 .
\]
Clearly $f_\lambda\in\mathcal{F}_{\mu,L}$, its minimizer is $w^*$, and
$\nabla f_\lambda(w)=\lambda(w-w^*)$. Applying the method to $f_\lambda$ gives
\[
\begin{aligned}
w_t &= w_0-\lambda\sum_{i=0}^{mt-1} a_{t,i}(z_i-w^*),\\
z_j &= w_0-\lambda\sum_{i=0}^{j-1} b_{j,i}(z_i-w^*).
\end{aligned}
\]
By induction, there exist real polynomials $p_t$ and $q_j$, independent of
$\lambda$ and $w_0$, such that
\[
w_t-w^*=p_t(\lambda)(w_0-w^*),\qquad
z_j-w^*=q_j(\lambda)(w_0-w^*),
\]
with
\[
\deg p_t\le mt,\qquad \deg q_j\le j,\qquad p_t(0)=q_j(0)=1 .
\]
Indeed, with $q_0=1$ they are given by
\[
\begin{aligned}
p_t(\lambda)&=1-\lambda\sum_{i=0}^{mt-1} a_{t,i}\,q_i(\lambda),\\
q_j(\lambda)&=1-\lambda\sum_{i=0}^{j-1} b_{j,i}\,q_i(\lambda).
\end{aligned}
\]
If $\deg q_i\le i$ for $i<j$, then $\deg(\lambda q_i)\le i+1\le j$, and
likewise $\deg(\lambda q_i)\le mt$ for $i\le mt-1$. At $\lambda=0$ all sums
vanish, so $p_t(0)=q_j(0)=1$.

Consequently,
\[
\|w_t-w^*\|^{1/(mt)}=|p_t(\lambda)|^{1/(mt)}\,\|w_0-w^*\|^{1/(mt)}.
\]
Since $w_0\neq w^*$, we have $\|w_0-w^*\|^{1/(mt)}\to1$, hence
\[
\limsup_{t\to\infty}\|w_t-w^*\|^{1/(mt)}=\limsup_{t\to\infty}|p_t(\lambda)|^{1/(mt)}.
\] 
Taking the supremum over the
subfamily $\{f_\lambda\}_{\lambda\in[\mu,L]}\subseteq\mathcal{F}_{\mu,L}$,
\[
\sup_{f\in\mathcal{F}_{\mu,L}}\limsup_{t\to\infty}\|w_t-w^*\|^{1/(mt)}
\;\ge\;
r:=\sup_{\lambda\in[\mu,L]}\limsup_{t\to\infty}|p_t(\lambda)|^{1/(mt)} .
\]
It therefore suffices to show $r\ge\rho:=\frac{\sqrt L-\sqrt\mu}{\sqrt L+\sqrt\mu}$. If $r=\infty$ this is trivial.
Otherwise fix any $s>r$; we show $s\ge\rho$. Since $s>r$ is arbitrary, this
gives $r\ge\rho$.

For $N\ge1$ define
\[
E_N=\bigl\{\lambda\in[\mu,L]:\ |p_t(\lambda)|\le s^{mt}
\ \text{ for all } t\ge N\bigr\}.
\]
\begin{itemize}
  \item Each $E_N$ is closed (hence measurable), being an intersection of the
        closed sets $\{|p_t|\le s^{mt}\}$.
  \item $E_N\subseteq E_{N+1}$.
  \item $\bigcup_N E_N=[\mu,L]$: for each $\lambda$,
        $\limsup_t|p_t(\lambda)|^{1/(mt)}\le r<s$, so
        $|p_t(\lambda)|\le s^{mt}$ for all sufficiently large $t$.
\end{itemize}
By continuity of Lebesgue measure from below, $|E_N|\to L-\mu$.

Let $T_n$ denote the Chebyshev polynomial of degree $n$. The Remez inequality
states: if $q$ is a polynomial with $\deg q\le n$ and $E\subseteq[-1,1]$ is
measurable with $|E|=\kappa>0$, then
\[
\sup_{[-1,1]}|q|\;\le\; T_n\!\Bigl(\frac{4-\kappa}{\kappa}\Bigr)\,\sup_{E}|q|.
\]
Transport this to $[\mu,L]$ by the affine map
\[
\varphi(\lambda)=\frac{L+\mu-2\lambda}{L-\mu},
\]
which maps $[\mu,L]$ onto $[-1,1]$. The image of $E_N$ has measure
$\kappa_N=\dfrac{2|E_N|}{L-\mu}\to 2$, so $\kappa_N>0$ for large $N$. Set
\[
c_N=\frac{4-\kappa_N}{\kappa_N}\ (\ge 1),\qquad c_N\to 1 .
\]
Since $\deg p_t\le mt$, for all $t\ge N$ (with $N$ large),
\[
\sup_{[\mu,L]}|p_t|\;\le\; T_{mt}(c_N)\,s^{mt}.
\]

The map $\varphi$ sends $0$ to $x_0=\dfrac{L+\mu}{L-\mu}>1$. Recall the
standard fact: if $\deg q\le n$ and $|q|\le 1$ on $[-1,1]$, then
$|q(x)|\le T_n(x)$ for all $x\ge 1$. Since $p_t(0)=1$, we have
$\sup_{[\mu,L]}|p_t|>0$, so we may apply this fact to
$(p_t\circ\varphi^{-1})/\sup_{[\mu,L]}|p_t|$, which has degree at most $mt$.
This gives, for $t\ge N$,
\[
1=|p_t(0)|\;\le\; T_{mt}(x_0)\,\sup_{[\mu,L]}|p_t|
\;\le\; T_{mt}(x_0)\,T_{mt}(c_N)\,s^{mt}.
\]

For $x\ge 1$ we have $T_n(x)\le \bigl(x+\sqrt{x^2-1}\bigr)^n$. Taking
$(mt)$-th roots in Step~3 gives, for all $t\ge N$,
\[
1\;\le\; s\,\bigl(x_0+\sqrt{x_0^2-1}\bigr)\,
\bigl(c_N+\sqrt{c_N^2-1}\bigr).
\]
Now
\[
x_0+\sqrt{x_0^2-1}
=\frac{L+\mu+2\sqrt{L\mu}}{L-\mu}
=\frac{(\sqrt L+\sqrt\mu)^2}{(\sqrt L-\sqrt\mu)(\sqrt L+\sqrt\mu)}
=\frac1\rho .
\]
Hence, for every large $N$,
\[
s\;\ge\;\frac{\rho}{c_N+\sqrt{c_N^2-1}} .
\]
Letting $N\to\infty$, we have $c_N\to 1$, so the denominator tends to $1$
and $s\ge\rho$.

Every $s>r$ satisfies $s\ge\rho$, hence $r\ge\rho$. Thus, we obtain
\[
\sup_{f\in\mathcal{F}_{\mu,L}}\limsup_{t\to\infty}\|w_t-w^*\|^{1/(mt)}
\;\ge\; r \;\ge\; \rho
=\frac{\sqrt L-\sqrt\mu}{\sqrt L+\sqrt\mu} .
\]
\end{proof}
Combining Theorem~\ref{thm:worst-case-upper-bound} and Theorem~\ref{thm:HB-instance-wise-rate} with $m=2^K$ yields the optimality of HB and NGNR-HB on $\mathcal{F}_{\mu, L}$ among the oblivious first-order methods given in Definition~\ref{def:oblivious-first-order-method}.

\subsection{Insatnce-wise Analysis}\label{subsection:Insatnce-wise}

In this section, we analyze the best achievable convergence rate of NGNR-HB and HB for a given objective function $f$.
Theorem~\ref{thm:HB-instance-wise-rate} establishes this rate for HB by using Lemma~\ref{lem:HB-spectral}, which follows immediately from Polyak~\cite{Polyak:Some-Methods-of-Speeding-Up+1964}.

\begin{lem}\label{lem:HB-spectral}
    For a symmetric matrix $H\in \mathbb{R}^{d\times d}$ and $\beta, \eta\ge 0$, define
    \[
        A = \begin{pmatrix} (1 + \beta)I_d - \eta H & -\beta I_d \\ I_d & 0 \end{pmatrix}.
    \]
    For any $0 < \mu \le L$ (with $d \ge 2$ whenever $\mu < L$), the following hold:
    \begin{itemize}
        \item $\sup\limits_{\mu=\lambda_{\min}(H)\le\lambda_{\max}(H) = L}\rho(A) < 1$ if and only if $\beta \in [0, 1)$ and $\eta \in \left(0, \  \frac{2(1+\beta)}{L}\right)$.
        \item $
        \inf\limits_{\beta, \eta\ge 0}
        \sup\limits_{\mu=\lambda_{\min}(H)\le\lambda_{\max}(H) = L} \rho(A)
        = \frac{\sqrt{L/\mu}-1}{\sqrt{L/\mu}+1}$,
        where the infimum is uniquely attained at $\beta = \left(\frac{\sqrt{L}-\sqrt{\mu}}{\sqrt{L}+\sqrt{\mu}}\right)^2$ and $\eta = \frac{4}{(\sqrt{L}+\sqrt{\mu})^2}$.
    \end{itemize}
\end{lem}

\begin{proof}
    By Polyak~\cite{Polyak:Some-Methods-of-Speeding-Up+1964}, we have
    \begin{itemize}
        \item $\sup\limits_{\mu\le\lambda_{\min}(H)\le\lambda_{\max}(H) \le L}\rho(A) < 1$ if and only if $\beta \in [0, 1)$ and $\eta \in \left(0, \  \frac{2(1+\beta)}{L}\right)$.
        \item $
        \inf\limits_{\beta, \eta\ge 0}
        \sup\limits_{\mu\le \lambda_{\min}(H)\le\lambda_{\max}(H) \le L} \rho(A)
        = \frac{\sqrt{L/\mu}-1}{\sqrt{L/\mu}+1}$,
        where the infimum is uniquely attained at $\beta = \left(\frac{\sqrt{L}-\sqrt{\mu}}{\sqrt{L}+\sqrt{\mu}}\right)^2$ and $\eta = \frac{4}{(\sqrt{L}+\sqrt{\mu})^2}$.
    \end{itemize}

    It therefore suffices to show that, for any
    $\beta,\eta\geq0$,
    \begin{align}\label{eq:sup-at-edge}
        \sup_{\mu\leq\lambda_{\min}(H)\leq
    \lambda_{\max}(H)\leq L}\rho(A)
    =
    \sup_{\mu=\lambda_{\min}(H)\leq
    \lambda_{\max}(H)=L}\rho(A).
    \end{align}

    Polyak \cite{Polyak:Some-Methods-of-Speeding-Up+1964} showed that
    \[
        \rho(A)
    =\sup_{\lambda\in\sigma(H)}r(\lambda),
    \]
    where $\sigma(H)$ is a set of eigenvalues of $H$ and
    \[
    r(\lambda)=
    \begin{cases}
    \sqrt{\beta},
    &
    |1+\beta-\eta\lambda|\leq 2\sqrt{\beta},
    \\[2mm]
    \displaystyle
    \frac{|1+\beta-\eta\lambda|
    +\sqrt{(1+\beta-\eta\lambda)^2-4\beta}}{2},
    &
    |1+\beta-\eta\lambda|>2\sqrt{\beta}.
    \end{cases}
    \]
    We have
    \[
    \bigcup_{\mu\leq\lambda_{\min}(H)\leq
    \lambda_{\max}(H)\leq L}\sigma(H) 
    =[\mu, L]
    = \bigcup_{\mu=\lambda_{\min}(H)\leq
    \lambda_{\max}(H)=L}\sigma(H) 
    .
    \]
    Hence, \eqref{eq:sup-at-edge} holds.
    
\end{proof}

\begin{thm}[Exact Convergence Rate of HB]\label{thm:HB-instance-wise-rate}
    Let $f\in C^{\infty}(\mathbb{R}^d)$ satisfy $\nabla f(w^*)=0$ and $0<\mu=\lambda_{\min}(\nabla^2 f(w^*)) \le \lambda_{\max}(\nabla^2 f(w^*)) = L<\infty$.
    Let $\mathcal{P}_{\mathrm{conv}} \subset [0,1)\times \mathbb{R}_{>0}$ denote the set of all parameter pairs $(\beta, \eta)$ for which there exist an open neighborhood $S$ of $(w^*,w^*)^\top$, a Lebesgue-null set $W\subset S$, and a constant $q(\beta,\eta)\in [0,1)$ such that every trajectory initialized in $S\setminus W$ stays in $S$ and satisfies $\limsup_{t\to\infty}\|w_t - w^*\|^{1/t} = q(\beta,\eta)$. Then
    \[
        \inf_{(\beta, \eta)\in \mathcal{P}_{\mathrm{conv}}} q(\beta, \eta)
        = q(\beta^*, \eta^*)
        = \frac{\sqrt{L/\mu}-1}{\sqrt{L/\mu}+1},
    \]
    where $\beta^*=\left(\frac{\sqrt{L}-\sqrt{\mu}}{\sqrt{L}+\sqrt{\mu}}\right)^2$ and $\eta^*=\frac{4}{(\sqrt{L}+\sqrt{\mu})^2}$.
\end{thm}

\begin{proof}
    We express the HB iteration as a first-order dynamical system $z_{t+1} = G(z_t)$ on $\mathbb{R}^{2d}$, where $z_t \coloneqq (w_t, w_{t-1})^\top \in \mathbb{R}^{2d}$ and
    \[
        G\begin{pmatrix} w_t \\ w_{t-1} \end{pmatrix} = \begin{pmatrix} w_t - \eta \nabla f(w_t) + \beta (w_t - w_{t-1}) \\ w_t \end{pmatrix}.
    \]
    Since $\nabla f(w^*) = 0$, the state $z^* \coloneqq (w^*, w^*)^\top$ is a fixed point of $G$, with Jacobian
    \[
        DG(z^*) = \begin{pmatrix} (1 + \beta)I_d - \eta \nabla^2 f(w^*) & -\beta I_d \\ I_d & 0 \end{pmatrix}.
    \]
    First, for any trajectory $\{z_t\}_{t\ge 0} = \{(w_t, w_{t-1})^\top\}_{t\ge 0}$, setting $e_t \coloneqq \|w_t - w^*\|$ gives $\max\{e_t^2, e_{t-1}^2\} \le \|z_t - z^*\|^2 \le 2\max\{e_t^2, e_{t-1}^2\}$. Taking the $1/(2t)$-th power and letting $t \to \infty$ (using $\lim_{t\to\infty} 2^{1/(2t)} = 1$ and $\lim_{t\to\infty} (t-1)/t = 1$) yields
    \begin{equation}\label{eq:rate-equivalence}
        \limsup_{t \to \infty} \|w_t - w^*\|^{1/t}
        = \max\left\{ \limsup_{t \to \infty} e_t^{1/t},\; \limsup_{t \to \infty} e_{t-1}^{1/t} \right\}
        = \limsup_{t \to \infty} \|z_t - z^*\|^{1/t}.
    \end{equation}

    Next, fix any $(\beta, \eta) \in [0, 1) \times \mathbb{R}_{>0}$ and set $\rho \coloneqq \rho(DG(z^*)) \ge 0$ and $\tau \coloneqq \min\{\rho, 1\} \in [0, 1]$. We show that there exist an open neighborhood $S_0 \subset \mathbb{R}^{2d}$ of $z^*$ and a Lebesgue-null set $W_0 \subset S_0$ such that for every open neighborhood $S \subseteq S_0$ of $z^*$ and every $z_0 \in S \setminus W_0$ whose trajectory stays in $S$,
    \begin{equation}\label{eq:unified-lower-bound}
        \limsup_{t \to \infty} \|w_t - w^*\|^{1/t} \ge \tau = \min\{\rho(DG(z^*)),\, 1\}.
    \end{equation}
    If $\tau = 0$, \eqref{eq:unified-lower-bound} holds trivially with $S_0 = \mathbb{R}^{2d}$ and $W_0 = \emptyset$. Suppose $\tau > 0$, and partition $\sigma(DG(z^*))$ into
    \[
        \sigma_{<\tau} \coloneqq \left\{\zeta \in \sigma(DG(z^*)) \;\middle|\; |\zeta| < \tau\right\},
        \qquad
        \sigma_{\ge \tau} \coloneqq \left\{\zeta \in \sigma(DG(z^*)) \;\middle|\; |\zeta| \ge \tau\right\}.
    \]
    Let $E_{\sigma_{<\tau}}, E_{\sigma_{\ge \tau}} \subset \mathbb{R}^{2d}$ be the corresponding real generalized eigenspaces, so that $\mathbb{R}^{2d} = E_{\sigma_{<\tau}} \oplus E_{\sigma_{\ge \tau}}$. Because $\rho \ge \tau > 0$, the set $\sigma_{\ge \tau}$ is non-empty, which implies $\dim(E_{\sigma_{\ge \tau}}) \ge 1$ and hence $\dim(E_{\sigma_{<\tau}}) = 2d - \dim(E_{\sigma_{\ge \tau}}) \le 2d - 1$. Since $\max_{\zeta \in \sigma_{<\tau}} |\zeta| < \tau \le 1$ (with $\max \emptyset = 0$), we may fix a spectral cut-off $\gamma \in (\max_{\zeta \in \sigma_{<\tau}} |\zeta|,\, \tau) \subset (0, 1)$. Note that $G \in C^\infty(\mathbb{R}^{2d}, \mathbb{R}^{2d})$ is a local diffeomorphism around $z^*$ when $\beta > 0$ (as $\det DG(z^*) = \beta^d \neq 0$), and even when $\beta = 0$ (where $DG(z^*)$ is singular), the Strong Stable Manifold Theorem holds for general $C^1$ endomorphisms \cite[Chapter~5, Appendix~III, Theorem~III.8 and Exercise~III.2]{Shub:Global-Stability-of-Dynamical-Systems+1987}. Applying this theorem at the cut-off $\gamma < 1$ yields an open neighborhood $S_0 \subset \mathbb{R}^{2d}$ of $z^*$ and a local $C^1$ invariant manifold $W_0 \coloneqq W^{ss}_{\sigma_{<\tau}}(z^*) \subset S_0$ tangent to $E_{\sigma_{<\tau}}$ at $z^*$ (with $W_0 = \{z^*\}$ if $\sigma_{<\tau} = \emptyset$) characterized by
    \[
        W_0 = \left\{ z_0 \in S_0 \;\middle|\; \{G^t(z_0)\}_{t\ge 0} \subset S_0 \text{ and } \sup_{t \ge 0} \gamma^{-t}\|G^t(z_0) - z^*\| < \infty \right\}.
    \]
    Since $\dim(W_0) = \dim(E_{\sigma_{<\tau}}) \le 2d - 1$, $W_0$ has Lebesgue measure zero in $\mathbb{R}^{2d}$. For any open neighborhood $S \subseteq S_0$ of $z^*$ and any $z_0 \in S \setminus W_0$ with $\{z_t\}_{t\ge 0} \subset S$, we have $\sup_{t\ge 0} \gamma^{-t}\|z_t - z^*\| = \infty$, so $\limsup_{t\to\infty} \|z_t - z^*\|^{1/t} \ge \gamma$. As $\gamma \in (\max_{\zeta \in \sigma_{<\tau}} |\zeta|,\, \tau)$ was arbitrary, letting $\gamma \uparrow \tau$ and applying \eqref{eq:rate-equivalence} establishes \eqref{eq:unified-lower-bound}.

    We now characterize $\mathcal{P}_{\mathrm{conv}}$ and $q(\beta, \eta)$:
    \begin{itemize}
        \item If $(\beta, \eta) \in \mathcal{P}_{\mathrm{conv}}$ with witnessing neighborhood $S$ and null set $W \subset S$, shrinking $S$ so that $S \subseteq S_0$ ensures that $(S \setminus W) \setminus W_0$ is non-empty (since $W \cup W_0$ is Lebesgue-null). Picking $z_0 \in (S \setminus W) \setminus W_0$ and using \eqref{eq:unified-lower-bound} gives
        \[
            1 > q(\beta, \eta) = \limsup_{t\to\infty} \|w_t - w^*\|^{1/t} \ge \min\{\rho(DG(z^*)),\, 1\},
        \]
        which forces $\rho(DG(z^*)) < 1$ and $q(\beta, \eta) \ge \rho(DG(z^*))$.
        \item Conversely, whenever $\rho(DG(z^*)) < 1$, Ostrowski's theorem \cite[Theorem~10.1.3]{Ortega:Iterative-Solution-of-Nonlinear-Equations+1970} provides an open neighborhood $S \subseteq S_0$ of $z^*$ on which every trajectory remains in $S$ and satisfies $\limsup_{t\to\infty} \|z_t - z^*\|^{1/t} \le \rho(DG(z^*))$. Combining \eqref{eq:rate-equivalence} and \eqref{eq:unified-lower-bound} with $W \coloneqq W_0 \cap S$ yields $\limsup_{t\to\infty} \|w_t - w^*\|^{1/t} = \rho(DG(z^*)) < 1$ for all $z_0 \in S \setminus W$, so $(\beta, \eta) \in \mathcal{P}_{\mathrm{conv}}$ with $q(\beta, \eta) = \rho(DG(z^*))$.
    \end{itemize}
    Consequently, $\mathcal{P}_{\mathrm{conv}} = \{(\beta, \eta) \in [0, 1) \times \mathbb{R}_{>0} : \rho(DG(z^*)) < 1\}$ and $q(\beta, \eta) = \rho(DG(z^*))$ on $\mathcal{P}_{\mathrm{conv}}$. By Lemma~\ref{lem:HB-spectral}, $\mathcal{P}_{\mathrm{conv}} = \{(\beta, \eta) : \beta \in [0, 1),\, 0 < \eta < \frac{2(1+\beta)}{L}\}$ and
    \[
        \inf_{(\beta, \eta)\in \mathcal{P}_{\mathrm{conv}}} q(\beta, \eta)
        = \inf_{\beta \in [0, 1),\, 0 < \eta < \frac{2(1+\beta)}{L}} \rho(DG(z^*))
        = \inf_{\beta, \eta \ge 0} \rho(DG(z^*))
        = \frac{\sqrt{L/\mu}-1}{\sqrt{L/\mu}+1},
    \]
    where the infimum is attained at $\beta^* = \left(\frac{\sqrt{L}-\sqrt{\mu}}{\sqrt{L}+\sqrt{\mu}}\right)^2$ and $\eta^* = \frac{4}{(\sqrt{L}+\sqrt{\mu})^2}$.
\end{proof}

Theorem~\ref{thm:HB-instance-wise-rate} indicates that the best instance-wise convergence rate of HB is determined by the maximum and minimum eigenvalues of the Hessian of the objective function at $w^*$.
Equivalently, for every objective function $f$ contained in
\[
\hat{\mathcal{F}}_{\mu, L}=\left\{f\in \mathcal{F}_{\mu, L} \mid \lambda_{\min}(\nabla^2 f(w^*))=\mu,\, \lambda_{\max}(\nabla^2 f(w^*))=L\right\}, 
\]
the optimal rate achievable by HB is $\frac{\sqrt{L/\mu}-1}{\sqrt{L/\mu}+1}$.
Theorem~\ref{thm:instance-wise-improvement-1} characterizes the achievable instance-wise rates of NGNR-HB on $\hat{\mathcal{F}}_{\mu, L}$.

\begin{thm}\label{thm:instance-wise-improvement-1}
    For any $K\ge 1$, there exists a partition $\hat{\mathcal{F}}_{\mu, L}=\bigcup_{q\in \left[0,\frac{\sqrt{L}-\sqrt{\mu}}{\sqrt{L}+\sqrt{\mu}}\right]}\mathcal{G}_{K,q}$ with $\mathcal{G}_{K,q}\neq \emptyset$ such that for any $q\in \left[0,\frac{\sqrt{L}-\sqrt{\mu}}{\sqrt{L}+\sqrt{\mu}}\right]$ and $f\in \mathcal{G}_{K,q}$, there exist parameters $\{\alpha_k\}_{k=0}^{K-1}$, $\beta$, and $\eta$, and a neighborhood $S$ of $(w^*,w^*)$ in $\mathbb{R}^{2d}$ such that NGNR-HB initialized at any $(w_0,w_{-1})\in S$ satisfies 
    \[
        \limsup_{t \to \infty} \|w_t - w^*\|^{1/t} \le q.
    \]
\end{thm}
\begin{proof}
    Fix $K\ge 1$ and $q\in \left[0,\frac{\sqrt{L}-\sqrt{\mu}}{\sqrt{L}+\sqrt{\mu}}\right]$.
    Set $\{\alpha_k\}_{k=0}^{K-1}$ as in Lemma \ref{lem:condition-number-at-minima}.
    For any $f \in \hat{\mathcal{F}}_{\mu, L}$, let $\Lambda_k$ denote the set of eigenvalues of $\nabla^2\phi_{k}(w^*)$.
    Since
    \[
        \nabla^2 \phi_{k+1}(w^*) = \left(I-2\alpha_k \nabla^2 \phi_{k}(w^*)\right)\nabla^2 \phi_{k}(w^*),
    \]
    the eigenvalues transform according to
    \[
        \Lambda_{K} = \left\{h_{K-1}\circ \cdots \circ h_{0}(\lambda) \mid \lambda\in \Lambda_0\right\},
    \]
    where $h_k(\lambda) \coloneqq (1-2\alpha_k\lambda)\lambda$.
    By the definition of $\alpha_k$, each $h_k:[\mu_k,L_k]\to [\mu_{k+1},L_{k+1}]$ is surjective for all $k\in \mathbb{N}\cup\{0\}$.
    Consequently, every $\hat{\lambda}_K\in [\mu_K,L_K]$ admits a preimage $\hat{\lambda}_0\in [\mu,L]$ satisfying $\hat{\lambda}_K = h_{K-1}\circ \cdots \circ h_{0}(\hat{\lambda}_0)$.
    Hence, for any $\hat{\mu}_K, \hat{L}_K \in [\mu_K, L_K]$ satisfying $\hat{\mu}_K\le \hat{L}_K$ there exists $f\in \hat{\mathcal{F}}_{\mu, L}$ such that 
    \[
        \hat{\mu}_K I \preceq \nabla^2 \phi_K(w^*) \preceq \hat{L}_K I.
    \]
    We choose $\hat{\mu}_K, \hat{L}_K$ so that $\frac{\sqrt{\hat{L}_K}-\sqrt{\hat{\mu}_K}}{\sqrt{\hat{L}_K}+\sqrt{\hat{\mu}_K}} = q$.
    Such $\hat{\mu}_K$ and $\hat{L}_K$ exist because the map $(\hat{\mu}_K, \hat{L}_K) \mapsto \frac{\sqrt{\hat{L}_K}-\sqrt{\hat{\mu}_K}}{\sqrt{\hat{L}_K}+\sqrt{\hat{\mu}_K}}$ is continuous on $\{\mu_K \le \hat{\mu}_K \le \hat{L}_K \le L_K\}$ with minimum $0$ and maximum $\frac{\sqrt{L_K}-\sqrt{\mu_K}}{\sqrt{L_K}+\sqrt{\mu_K}}$.

    Finally, following the argument in the proof of Theorem \ref{thm:worst-case-upper-bound} with $\hat{\mu}_K$ and $\hat{L}_K$ in place of $\mu_K$ and $L_K$, there exists an open neighborhood $S \subset \mathbb{R}^{2d}$ of $(w^*, w^*)^\top$ such that NGNR-HB initialized at any $(w_0, w_{-1}) \in S$ satisfies $\lim_{t\to\infty} w_t = w^*$ and
    \[
        \limsup_{t \to \infty} \|w_t - w^*\|^{1/t} \le \frac{\sqrt{\hat{L}_K}-\sqrt{\hat{\mu}_K}}{\sqrt{\hat{L}_K}+\sqrt{\hat{\mu}_K}} =q.
    \]
    This completes the proof.
\end{proof}

Since HB's best instance-wise rate is $\frac{\sqrt{L}-\sqrt{\mu}}{\sqrt{L}+\sqrt{\mu}}$ for all $f\in \hat{\mathcal{F}}_{\mu, L}$, NGNR-HB never degrades the instance-wise rate on $\hat{\mathcal{F}}_{\mu, L}$.
Specifically, there exist instances for which the achievable rate is arbitrarily close to $0$.
This is a notable finding, as it indicates that NGNR-HB has the potential to overcome the curse of the condition number.

At the same time, Theorem~\ref{thm:instance-wise-improvement-1} demonstrates the existence of instances $f\in \hat{\mathcal{F}}_{\mu, L}$ for which NGNR-HB cannot improve upon HB's optimal rate for a fixed $K$.
Theorem~\ref{thm:instance-wise-improvement-2} shows that this limitation is resolved by using different values of $K$.
\begin{thm}\label{thm:instance-wise-improvement-2}
    For every $f\in \mathcal{F}_{\mu, L}$ with $\mu<L$, there exists a subset $I\subset \mathbb{N}$ with $|I|\le d-1$ such that, for any $K\in \mathbb{N}\setminus I$, there exist parameters $\{\alpha_k\}_{k=0}^{K-1}$, $\beta$, and $\eta$, and a neighborhood $S$ of $(w^*,w^*)$ in $\mathbb{R}^{2d}$ for which NGNR-HB initialized at any $(w_0,w_{-1})\in S$ satisfies $\lim_{t\to\infty}w_t = w^*$ and
    \[
        \limsup_{t \to \infty} \|w_t - w^*\|^{1/\left(t 2^K\right)} < \frac{\sqrt{L}-\sqrt{\mu}}{\sqrt{L}+\sqrt{\mu}}.
    \]
\end{thm}

\begin{proof}
    Fix $f\in \mathcal{F}_{\mu, L}$ with $\mu<L$, and define the sequences $\{L_k\}_{k\ge 0}$, $\{\mu_k\}_{k\ge 0}$, and $\{\alpha_k\}_{k\ge 0}$ as in Lemma \ref{lem:condition-number-at-minima}.
    By Lemma \ref{lem:condition-number-at-minima}, $\mu_k I_d \preceq \nabla^2 \phi_k(w^*) \preceq L_k I_d$ for all $k\in \mathbb{N}$, and hence
    \[
        \frac{\lambda_{\max}(\nabla^2 \phi_k(w^*))}{\lambda_{\min}(\nabla^2 \phi_k(w^*))} \le \frac{L_k}{\mu_k}, \quad \forall k\in\mathbb{N}.
    \]
    Define $I \subset \mathbb{N}$ as the set of indices where equality holds:
    \[
        I :=
         \left\{ i\in \mathbb{N} \;\middle|\; \lambda_{\min}(\nabla^2 \phi_i(w^*)) = \mu_i \text{ and } \lambda_{\max}(\nabla^2 \phi_i(w^*)) = L_i \right\}.
    \]
    We first show that $|I| \le d-1$.
    If $I = \emptyset$, then $|I| = 0 \le d-1$ holds trivially.
    Suppose now that $I \neq \emptyset$.
    
    For each $k\in \mathbb{N}\cup\{0\}$, let $\Lambda_k$ denote the set of eigenvalues of $\nabla^2 \phi_k(w^*)$.
    Since $\nabla^2 \phi_{j+1}(w^*) = (I_d - 2\alpha_j \nabla^2 \phi_j(w^*))\nabla^2 \phi_j(w^*)$, we can express $\Lambda_k$ for any $k\in\mathbb{N}$ as
    \[
        \Lambda_k = \left\{ H_k(\lambda) \;\middle|\; \lambda \in \Lambda_0 \right\},
        \qquad H_k \coloneqq h_{k-1} \circ \cdots \circ h_0,
    \]
    where $h_j(\lambda) \coloneqq (1 - 2\alpha_j \lambda)\lambda$.
    By the definition of $I$, for every $i\in I$ we have $\mu_i, L_i \in \Lambda_i$, and there exist $\lambda_{i,1}, \lambda_{i,2} \in \Lambda_0$ such that 
    \[
        H_i(\lambda_{i,1}) = \mu_i \quad \text{and} \quad H_i(\lambda_{i,2}) = L_i.
    \]
    Note that since $\mu_0 = \mu < L = L_0$, an induction on $L_{k+1} - \mu_{k+1} = \frac{(L_k - \mu_k)^2}{4(L_k + \mu_k)} > 0$ gives $\mu_k < L_k$ for all $k\in \mathbb{N}\cup\{0\}$.
    Furthermore, by the choice of $\alpha_k = \frac{1}{2(L_k+\mu_k)}$, we have $h_k(\mu_k) = h_k(L_k) = \mu_{k+1}$ for all $k\in \mathbb{N}\cup\{0\}$.
    Consequently, for any $i_1, i_2 \in I$ with $i_1 < i_2$, 
    \[
        H_{i_2}(\lambda_{i_1, 2}) = \mu_{i_2} \neq L_{i_2} = H_{i_2}(\lambda_{i_2, 2}),
    \]
    which implies $\lambda_{k_1, 2} \neq \lambda_{k_2, 2}$.
    Thus, the $|I|$ eigenvalues $\{\lambda_{k,2} \mid k\in I\} \subset \Lambda_0$ are pairwise distinct.
    
    Moreover, letting $k_{\min} \coloneqq \min I$, we have $H_k(\lambda_{k_{\min}, 1}) = (h_{k-1}\circ\cdots\circ h_{k_{\min}})(\mu_{k_{\min}}) = \mu_k \neq L_k = H_k(\lambda_{k,2})$ for every $k\in I$ (with the empty composition understood as the identity when $k = k_{\min}$), so $\lambda_{k_{\min}, 1} \notin \{\lambda_{k,2} \mid k\in I\}$.
    Hence, $\Lambda_0$ contains at least $|I| + 1$ distinct eigenvalues of $\nabla^2 f(w^*) \in \mathbb{R}^{d\times d}$, which yields $|I| \le d-1$.

    Thus, it is shown that 
    \[
        \frac{\lambda_{\max}(\nabla^2 \phi_K(w^*))}{\lambda_{\min}(\nabla^2 \phi_K(w^*))} 
        <
        \frac{L_K}{\mu_K}, \quad \forall K\in\mathbb{N}\setminus I.
    \]
    
    Finally, following the latter part of the proof of Theorem \ref{thm:instance-wise-improvement-1} yields the desired result.
\end{proof}
Specifically, Theorem~\ref{thm:instance-wise-improvement-2} shows that, for a fixed $f\in\hat{\mathcal{F}}_{\mu,L}$, there are at most $d-1$ values of $K$ for which NGNR-HB fails to improve upon HB's instance-wise convergence rate.
Hence, the instance-wise improvement of NGNR-HB is likely to hold for practical choices of $K$.

Finally, Theorem~\ref{thm:finite-time-termination} shows that under an optimal choice of parameters—which can be estimated given knowledge of all eigenvalues of $\nabla^2 f(w^*)$—NGNR-HB achieves an asymptotic linear convergence rate of $0$.
\begin{thm}\label{thm:finite-time-termination}
    For any $f\in \mathcal{F}_{\mu, L}$ and $K\ge d-1$, there exist $\{\alpha_k\}_{k=0}^{K-1}$, $\beta$, and $\eta>0$ such that NGNR-GD initialized sufficiently close to $w^*$ satisfies
    \[
    \limsup_{t \to \infty} \|w_t - w^*\|^{1/t} =0.
    \]
\end{thm}
\begin{proof}
    Fix $f\in \mathcal{F}_{\mu, L}$.
    For each $k\in \mathbb{N}\cup\{0\}$, let $\Lambda_k$ denote the set of eigenvalues of $\nabla^2 \phi_k(w^*)$, given by
    \[
        \Lambda_k = \left\{ H_k(\lambda) \;\middle|\; \lambda \in \Lambda_0 \right\},
        \qquad H_k \coloneqq h_{k-1} \circ \cdots \circ h_0,
    \]
    where $h_j(\lambda) \coloneqq (1 - 2\alpha_j \lambda)\lambda$.
    Let $\left|\operatorname{supp}(\Lambda_k)\right|$ denotes the number of distinct elements of $\Lambda_k$.
    Then, $\left|\operatorname{supp}(\Lambda_{k+1})\right| \le \left|\operatorname{supp}(\Lambda_k)\right|$ holds for all $k\in \mathbb{N}\cup\{0\}$.
    Moreover, setting $\alpha_k = \frac{1}{2(\max\Lambda_{k} +\min\Lambda_{k})}$ yields
    \[
    h_k(\max\Lambda_{k}) = \frac{\max\Lambda_{k} \min\Lambda_{k}}{\max\Lambda_{k} +\min\Lambda_{k}} = h_k(\min\Lambda_{k}).
    \]
    Therefore, if $\left|\operatorname{supp}(\Lambda_k)\right|\ge 2$, we have 
    \[
        \left|\operatorname{supp}(\Lambda_{k+1})\right| \le \left|\operatorname{supp}(\Lambda_k)\right|-1.
    \]
    By induction, for all $K\ge d-1$, it follows $\left|\operatorname{supp}(\Lambda_K)\right|=1$.
    Letting $\lambda\in \Lambda_K$, this implies 
    \[
        \lambda I \preceq \nabla^2 \phi_K(w^*) \preceq \lambda I,
    \]
    Thus, following the proof of Theorem, setting $\beta=0, \eta=1/\lambda$ yields the desired rate.
\end{proof}

Specifically, for a quadratic objective function, this implies that NGNR-HB reaches the minimizer after $2^K$ gradient evaluations.
Admittedly, this is less efficient than Gradient Descent (GD) with adaptive step sizes and the Conjugate Gradient (CG) method, both of which reach the minimizer in $K$ gradient evaluations.
In contrast, however, GD with adaptive step sizes cannot guarantee the optimal worst-case convergence rate for iterations fewer than the dimension $d$, and the standard CG method cannot be directly applied to non-quadratic functions with theoretical guarantees.

\section{Discussion}
We now discuss how optimal parameters are constructed in instance-wise optimal rate.
In HB, the optimal parameters are determined by $\lambda_{\max}(\nabla^2 f(w^*))$ and $\lambda_{\min}(\nabla^2 f(w^*))$, as established in Theorem \ref{thm:HB-instance-wise-rate}.

For NGNR-HB to achieve the rate established in Theorem \ref{thm:instance-wise-improvement-1}, we first need $\lambda_{\max}(\nabla^2 f(w^*))$ and $\lambda_{\min}(\nabla^2 f(w^*))$ as similar to HB.
We then construct $\alpha_k$ as in Lemma \ref{lem:condition-number-at-minima} with $L_0=\lambda_{\max}(\nabla^2 f(w^*))$ and $\mu_0=\lambda_{\min}(\nabla^2 f(w^*))$.
Furthermore, $\lambda_{\max}(\nabla^2 \phi_K(w^*))$ and $\lambda_{\min}(\nabla^2 \phi_K(w^*))$ are required.
Specifically, they satisfy $\lambda_{\max}(\nabla^2 \phi_K(w^*)), \lambda_{\min}(\nabla^2 \phi_K(w^*)) \in [\mu_K, L_K]$, where $\mu_K$ and $L_K$ are defined as in Lemma \ref{lem:condition-number-at-minima} with $L_0=\lambda_{\max}(\nabla^2 \phi_K(w^*))$ and $\mu_0=\lambda_{\min}(\nabla^2 \phi_K(w^*))$.

For NGNR-HB to achieve the rate established in Theorem \ref{thm:instance-wise-improvement-1}, knowledge of all eigenvalues of $\nabla^2 f(w^*)$ is required.

Although NGNR-HB with any $K\in\mathbb{N}\cup\{0\}$ achieves worst case optimal rate ($K=0$ reduces to the standard HB), the use of $K\ge 1$ is motivated by Theorem \ref{thm:instance-wise-improvement-1} and $K\ge 2$ is motivated by Theorems \ref{thm:instance-wise-improvement-2} and \ref{thm:finite-time-termination}.
However, from the perspective of practical implementation, larger values of $K$ require a larger memory of order $\mathcal{O}(dK)$.
Moreover, numerical errors from finite-difference approximations accumulate as $K$ increases, imposing a more restrictive condition on the initial points.
Therefore, starting grid search with $K=1$ is the most natural choice in practice.
For a fixed $K$, we can also relax the smoothness assumption on $f$.
Earlier, we assumed $f\in C^{\infty}(\mathbb{R}^d)$ so that $\phi_K$ is well-defined, $\nabla^2\phi_K$ exists, and $Dv_K^{\epsilon}$ is continuously differentiable for all $K\ge 0$.
For any fixed $K\in \mathbb{N}$, however, $f\in C^{2+K}(\mathbb{R}^d)$ suffices for all of these properties to hold.
Consequently, Theorems \ref{thm:worst-case-upper-bound} and \ref{thm:instance-wise-improvement-1} remain valid under the weaker assumption $f\in C^{2+K}(\mathbb{R}^d)$.

\section{Numerical experiments}
Our convergence rates depend only on the eigenvalue distribution of \(\nabla^2 f(w^*)\), as established through a quadratic approximation under the assumption that \(f\) is sufficiently smooth. Accordingly, in all experiments, we consider strongly convex quadratic functions \(f\in\hat{\mathcal{F}}_{1,10,000}\) with \(d=100\).
The parameters \(\{\alpha_k\}\) of NGNR-HB are chosen according to Lemma~\(\ref{lem:condition-number-at-minima}\), with \(L_0=10,000\) and \(\mu_0=1\).
We refer to the parameters specified in Theorem~\(\ref{thm:worst-case-upper-bound}\) as \textit{robust parameters}, as they are designed to provide a favorable worst-case convergence guarantee. In contrast, we refer to the parameters satisfying the conditions of Theorem~\(\ref{thm:instance-wise-improvement-1}\) as \textit{optimal parameters}, as they optimize the instance-wise convergence rate for a given objective function \(f\). Since \(f\) is quadratic, the optimal parameters can be determined analytically. Specifically, when \(K=0\), the robust and optimal parameters coincide.

\begin{figure}[htbp]
\begin{center}
\includegraphics[width=119mm]{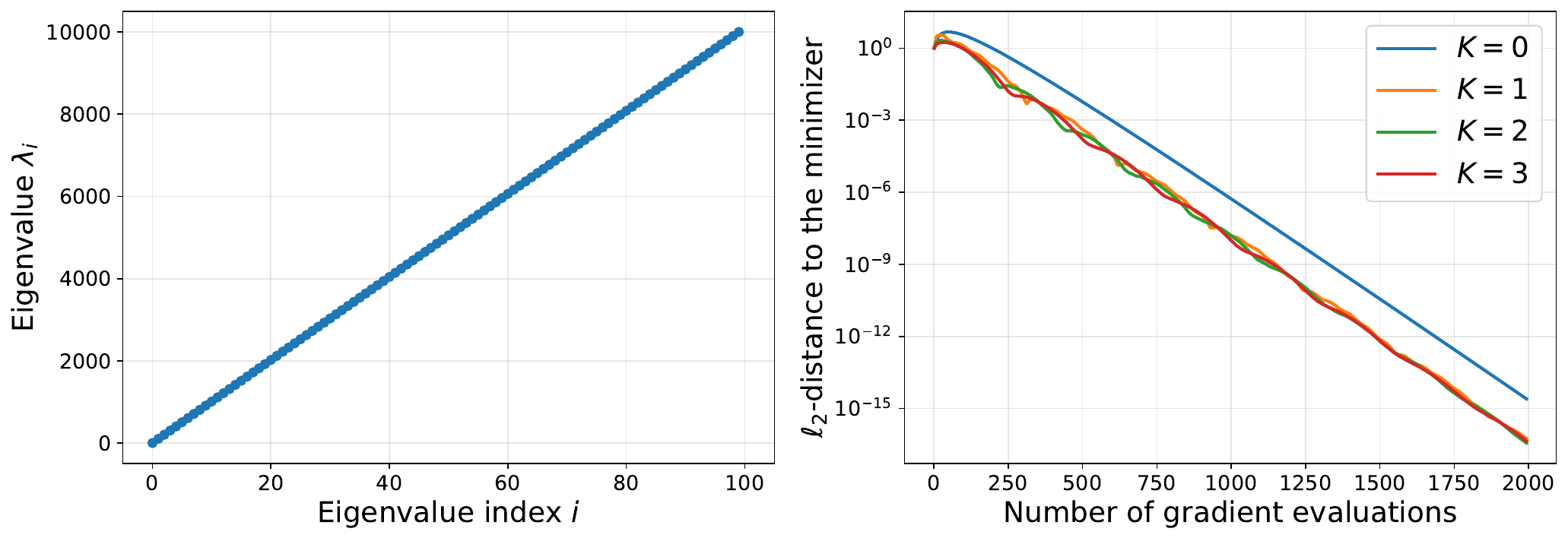}
\caption[Comparison of NGNR-HB with different values of $K$]
{(Left) Distribution of eigenvalues of $\nabla^2 f(w^*)$. (Right) Transition of the $\ell_2$-distance to the minimizer for NGNR-HB with different values of $K$.}
\label{Fig:K-robust}
\end{center}
\end{figure}

Figure~\ref{Fig:K-robust} considers a setting in which $\nabla^2 f(w^*)$ has 100 eigenvalues uniformly distributed over $[1,10{,}000]$, which constitutes a hard instance for both HB and NGNR-HB.
The left panel displays the eigenvalue distribution, while the right panel shows the evolution of the $\ell_2$-distance to the minimizer for NGNR-HB with \textit{robust parameters} and different values of $K$.
The results indicate that the convergence rates per gradient evaluation are nearly identical across different values of $K$, as predicted by Theorems~\ref{thm:worst-case-upper-bound}, \ref{thm:lower-bound}, and \ref{thm:HB-instance-wise-rate}.

\begin{figure}[htbp]
\begin{center}
\includegraphics[width=119mm]{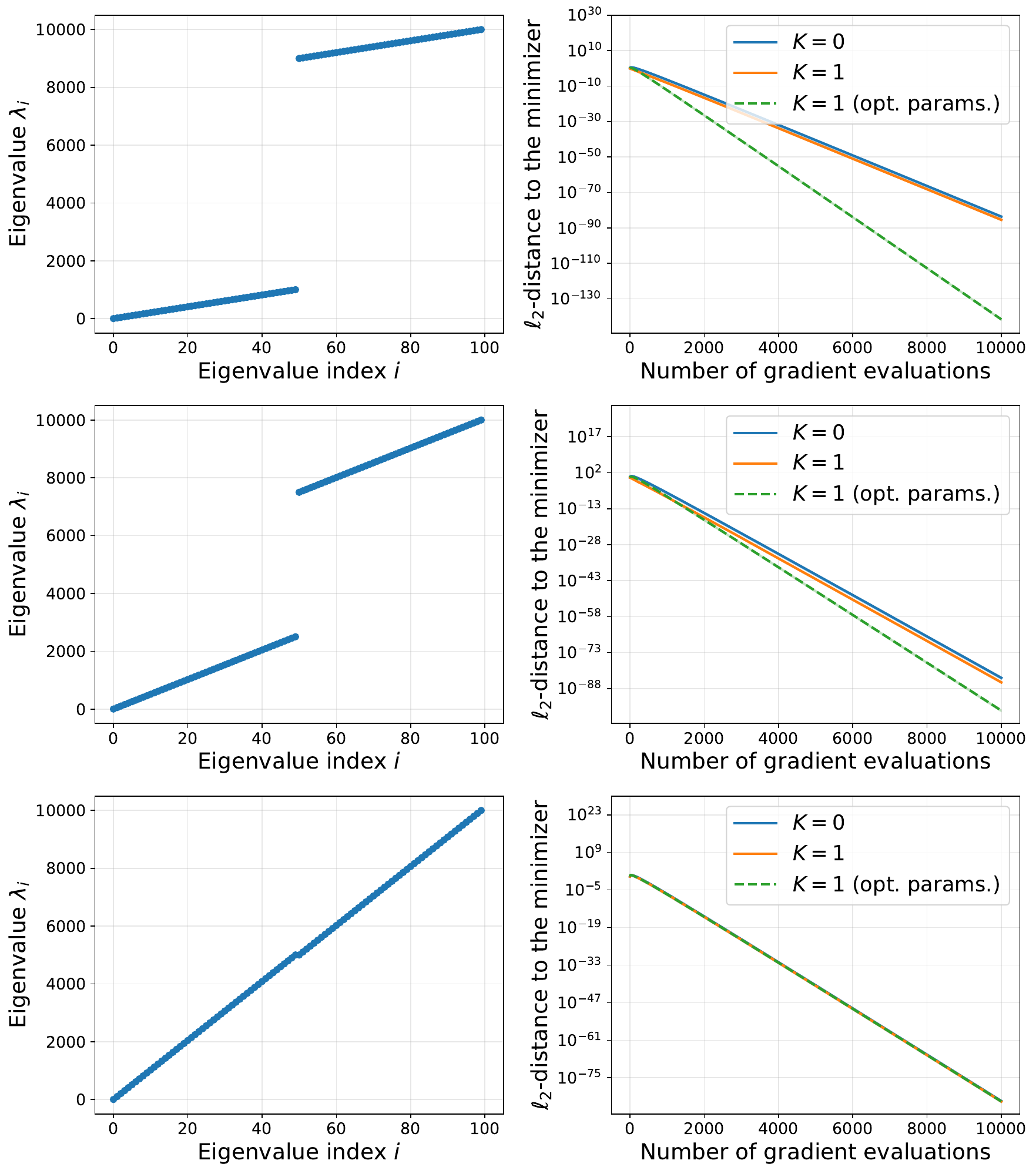}
\caption[Comparison of NGNR-HB with robust and optimal parameter choices]
{(Left column) Distribution of eigenvalues of $\nabla^2 f(w^*)$. (Right column) Transition of the $\ell_2$-distance to the minimizer for NGNR-HB with the standard and optimal parameters.}
\label{Fig:instance-param}
\end{center}
\end{figure}

Figure~\ref{Fig:instance-param} considers a setting in which \(\nabla^2 f(w^*)\) has 100 eigenvalues: 50 are uniformly distributed over \([1,10{,}000\theta]\), and the remaining 50 are uniformly distributed over \([10{,}000(1-\theta),10{,}000]\). The three rows correspond to \(\theta=0.1\), \(0.25\), and \(0.5\), from top to bottom.
The left column displays the eigenvalue distribution, while the right column shows the evolution of the \(\ell_2\)-distance to the minimizer for three configurations of NGNR-HB: \(K=0\) with robust (equivalently, optimal) parameters, \(K=1\) with robust parameters, and \(K=1\) with optimal parameters.

In the first two rows, NGNR-HB with \(K=1\) and optimal parameters outperforms the configuration with \(K=0\), as predicted by Theorem~\ref{thm:instance-wise-improvement-1}. Furthermore, the advantage of using optimal parameters over robust parameters becomes more pronounced as the eigenvalues become increasingly concentrated near the endpoints of the interval.

This behavior can be understood through the relationship between the eigenvalue distribution of $\nabla^2 f(w^*)$ and the largest eigenvalue of $\nabla^2 \phi_1(w^*)$.
Lemma~\ref{lem:condition-number-at-minima} establishes that
$\lambda_{\max}(\nabla^2 \phi_1(w^*))\leq L_1$, where equality holds if and only if $\nabla^2 f(w^*)$ has an eigenvalue equal to $(L_0+\mu_0)/2$.
Furthermore, one can show that $\lambda_{\max}(\nabla^2 \phi_1(w^*))$ decreases as the minimum gap between the eigenvalues of $\nabla^2 f(w^*)$ and $(L_0+\mu_0)/2$ increases.
Therefore, when the eigenvalues of $\nabla^2 f(w^*)$ are concentrated away from the midpoint, the actual largest eigenvalue of $\nabla^2 \phi_1(w^*)$ is smaller than the worst-case upper bound $L_1$.
Consequently, the optimal parameters, which account for this smaller eigenvalue, deviate from the robust parameters designed based on the worst-case bound.

\begin{figure}[htbp]
\begin{center}
\includegraphics[width=119mm]{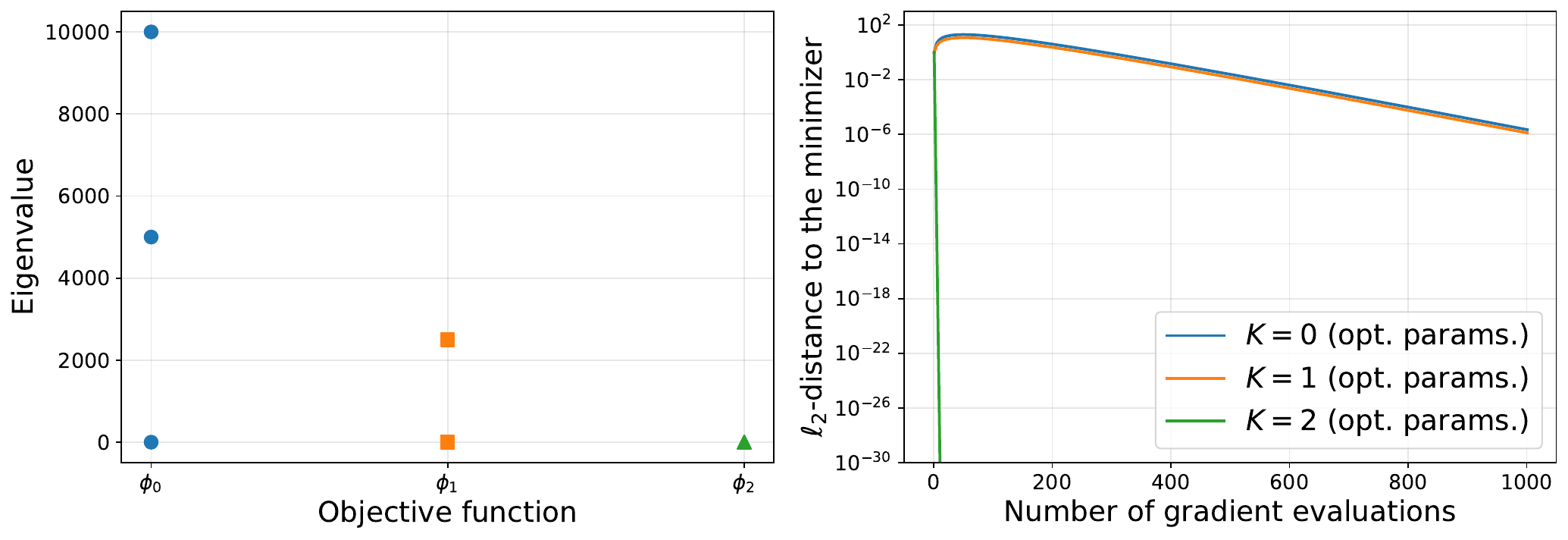}
\caption[Comparison of NGNR-HB with optimal parameters on a hard instance]
{(Left) Distributions of eigenvalues of $\nabla^2 \phi_k(w^*)$ for $k=0,1,2$. (Right) Transition of the $\ell_2$-distance to the minimizer for NGNR-HB with optimal parameters for different values of $K$.}
\label{Fig:different-K}
\end{center}
\end{figure}

Finally, we demonstrate Theorems~\ref{thm:instance-wise-improvement-2} and~\ref{thm:finite-time-termination} in Figure~\ref{Fig:different-K}, which considers an objective function $f$ whose Hessian at the minimizer has three distinct eigenvalues, $\{1, (1+10{,}000)/2, 10{,}000\}$.
Since $(1+10{,}000)/2=(L_0+\mu_0)/2$, this is a hard instance for $K=1$, for which the robust and optimal parameters coincide.
Consequently, no instance-wise improvement is achieved, as evidenced by the overlapping convergence curves for $K=0$ and $K=1$ in the right panel.
The left panel shows the eigenvalue distributions of $\nabla^2\phi_K(w^*)$ for $K=0,1,2$.
As $K$ increases, the number of distinct eigenvalues decreases, reaching one at $K=2$.
Since $f$ is quadratic, it follows that, for $K\geq 2$, $\phi_K$ takes the form $\phi_K(w)=\frac{\lambda_K}{2}\|w-w^*\|^2$ for some $\lambda_K>0$.
In this case, NGNR-HB with $\beta=0$ and $\eta=1/\lambda_K$ reaches the minimizer in a single step, as established by Theorem~\ref{thm:finite-time-termination}.
Thus, despite being a hard instance for $K=1$ (Theorem~\ref{thm:instance-wise-improvement-2}), the same objective function admits finite-time termination for $K\geq 2$.
The right panel illustrates this behavior; the computed distance to the minimizer does not become exactly zero because of finite-precision arithmetic.

\newpage
\section{Conclusion}

In this work, we considered HB, which achieves the optimal worst-case convergence rate over \(\mathcal{F}_{\mu,L}\) among several classes of gradient-based methods. Despite its worst-case optimality, the best achievable instance-wise convergence rate of HB for a given objective function \(f\) is still governed by the condition number of the Hessian at the minimizer.

To mitigate the dependence of the convergence rate on this condition number, we have proposed NGNR-HB, which introduces two types of additional parameters, \(K\) and \(\{\alpha_k\}_{k=1}^{K-1}\), to the HB method. We have established a robust construction of \(\{\alpha_k\}_{k=1}^{K-1}\) that guarantees the same optimal worst-case convergence rate as HB. Furthermore, different choices of \(K\) alter both the eigenvalue distribution of the Hessian of the objective function to which HB is applied and the corresponding set of hard instances. As a result, for a given \(f\in\mathcal{F}_{\mu,L}\), NGNR-HB achieves a strictly better instance-wise convergence rate than HB for all but finitely many choices of \(K\).

From a practical perspective, NGNR-HB can be beneficial in settings where hyperparameters are extensively tuned, as is common in machine learning through grid search. While applying HB requires knowledge of the maximum and minimum eigenvalues of \(\nabla^2 f(w^*)\), applying NGNR-HB requires the corresponding eigenvalues of \(\nabla^2\phi_K(w^*)\). When \(\{\alpha_k\}_{k=1}^{K-1}\) is chosen according to Lemma \ref{lem:condition-number-at-minima}, these eigenvalues lie in the interval \([\mu_K,L_K]\). An important direction for future work is to develop effective methods for estimating or searching for these eigenvalues.

\newpage

\bibliography{reference} 
\bibliographystyle{plain}

\newpage

\end{document}